\documentclass[11pt]{amsart}
\usepackage{amsmath,amssymb,amsthm,mathtools,tikz}
\usepackage[hidelinks]{hyperref}
\newtheorem{theorem}{Theorem}[section]

\newtheorem{lemma}[theorem]{Lemma}
\newtheorem{corollary}[theorem]{Corollary}
\theoremstyle{definition}
\newtheorem{definition}[theorem]{Definition}

\newtheorem{remark}[theorem]{Remark}

\newcommand{\kk}{\Bbbk}
\newcommand{\R}{\mathcal R}

\DeclareMathOperator{\reg}{reg}

\DeclareMathOperator{\pd}{pd}
\DeclareMathOperator{\depthop}{depth}

\title[Rees algebras of sums of ideals]{Projective dimension and regularity of Rees algebras of sums of ideals}
\author{Tran Quang Hoa}
\address{University of Education, Hue University, 34 Le Loi, Hue City, Vietnam}
\email{tranquanghoa@hueuni.edu.vn}
\author{Cao Huy Linh}
\address{University of Education, Hue University, 34 Le Loi, Hue City, Vietnam}
\email{caohuylinh@hueuni.edu.vn}
\author{Thanh Vu}
\address{Institute of Mathematics, VAST, 18 Hoang Quoc Viet, Hanoi, Vietnam}
\email{vuqthanh@gmail.com}
\date{}
\subjclass[2020]{13D02, 13A30, 05E40}
\keywords{Rees algebra, sum of ideals, Cohen-Macaulay, regularity, projective dimension}
\begin{document}
\raggedbottom

\begin{abstract}
Let $A = \kk[x_1,\ldots,x_p]$ and $B = \kk[y_1,\ldots,y_q]$ be polynomial rings over a field $\kk$, and set $R = A \otimes_{\kk} B$. Let $I \subseteq A$ and $J \subseteq B$ be nonzero proper homogeneous ideals. We prove that
\[
\pd \R(I + J) = \pd \R(I) + \pd \R(J) + 1,
\]
where $\R(K)$ denotes the Rees algebra of an ideal $K$. As a consequence, we show that $\R(I + J)$ is Cohen--Macaulay if and only if both $\R(I)$ and $\R(J)$ are Cohen--Macaulay. Furthermore, if $I$ and $J$ are generated in the same degree $d \ge 1$, then, with respect to their standard $\mathbb N$-gradings, we prove that
\[
\reg \R(I + J)
=
\max\{\reg \R(I),1\}
+
\max\{\reg \R(J),1\}
+d-2.
\]
In particular, this formula yields an affirmative answer to a question of Herzog and Hibi concerning the regularity of Rees algebras of edge ideals of graphs.
\end{abstract}

\maketitle

\section{Introduction}

Let $A = \kk[x_1,\ldots,x_p]$ and $B = \kk[y_1,\ldots,y_q]$ be polynomial rings over a field $\kk$ in disjoint sets of indeterminates, with $p,q \ge 1$. Set
\[
R = A \otimes_{\kk} B
\cong \kk[x_1,\ldots,x_p,y_1,\ldots,y_q].
\]
We endow $A$, $B$, and $R$ with their standard gradings, where
$\deg x_i = \deg y_j = 1$, and denote their homogeneous maximal ideals by
\[
\mathfrak{m}_A = (x_1,\ldots,x_p), \quad
\mathfrak{m}_B = (y_1,\ldots,y_q), \quad
\text{and} \quad
\mathfrak{m}_R = (\mathfrak{m}_A,\mathfrak{m}_B).
\]
For ideals $I \subseteq A$ and $J \subseteq B$, we write $I+J$ for the ideal
$IR+JR$ of $R$.

The homological invariants of powers of $I+J$ have been studied by
Ha, Trung, and Trung~\cite{HTT} and by Nguyen and Vu~\cite{NV}.
Further algebraic properties of powers of $I+J$ have also been investigated:
Nguyen and Tran~\cite{NT} studied their associated primes, while Ficarra
and Marques~\cite{FM} studied their $\mathrm{v}$-numbers.

In this note, we study the homological invariants of the Rees algebra of
$I+J$, which encodes all powers of this ideal. Our main results concern
the projective dimension and Castelnuovo--Mumford regularity of this
Rees algebra. The regularity of Rees algebras has been studied in
various settings; see, for example, Herzog, Popescu, and Trung~\cite{HPT}.
For edge ideals, Cid-Ruiz~\cite{CR} computed the regularity of Rees
algebras in the bipartite case, while Herzog and Hibi~\cite{HH}
established bounds in terms of matching numbers. More recently,
Hoa, Linh, and Vu~\cite{HLV} characterized the graphs for which
normal Rees algebras of edge ideals have regularity equal to their
matching numbers. Our results provide additional information on
the regularity of Rees algebras arising from sums of ideals in disjoint
sets of variables. We begin by introducing some notation.

Let $P = \kk[z_1,\ldots,z_n]$ be a standard graded polynomial ring over
$\kk$, with homogeneous maximal ideal
$\mathfrak{m}_P = (z_1,\ldots,z_n)$, and let $K \subseteq P$ be a nonzero
proper homogeneous ideal. The Rees algebra and the associated graded
ring of $K$ are defined by
\[
\R(K) = \bigoplus_{j \ge 0} K^j t^j \subseteq P[t]
\quad \text{and} \quad
\operatorname{gr}_K(P)
= \R(K)/K\R(K)
= \bigoplus_{j \ge 0} K^j/K^{j+1},
\]
where $t$ is an indeterminate over $P$. We denote by
\[
\R(K)_+ = \bigoplus_{j \ge 1} K^j t^j
\]
the ideal of elements of positive $t$-degree in $\R(K)$.

Suppose that $K=(f_1,\ldots,f_r)$ is a minimal homogeneous generating set,
where $\deg f_i=d_i\ge 1$ for all $i$. The Rees algebra $\R(K)$ carries
a natural $\mathbb N^2$-grading induced by
\[
\deg z_\ell=(1,0)
\quad\text{and}\quad
\deg t=(0,1).
\]
In particular, $\deg(f_i t)=(d_i,1)$ for each $i$. Thus, $\R(K)$ is
also positively $\mathbb N$-graded under any totalization
\[
(a,b)\longmapsto a+wb
\]
for which $d_i+w\ge 1$ for all $i$. In particular, when $K$ is generated
in a single degree $d$, we use the standard $\mathbb N$-grading on
$\R(K)$ given by
\[
\deg z_\ell=1
\quad\text{and}\quad
\deg(f_i t)=1.
\]
With this grading, $\R(K)$ is a standard graded algebra over $\kk$.

We are now ready to state our main results.

\begin{theorem}\label{thm:pd}
Let $A = \kk[x_1,\ldots,x_p]$ and
$B = \kk[y_1,\ldots,y_q]$ be polynomial rings over a field $\kk$, and
set $R=A\otimes_{\kk}B$. Let $I\subseteq A$ and $J\subseteq B$ be
nonzero proper homogeneous ideals. Then
\[
\pd \R(I+J)
=
\pd \R(I)+\pd \R(J)+1.
\]
In particular, $\R(I+J)$ is Cohen--Macaulay if and only if both
$\R(I)$ and $\R(J)$ are Cohen--Macaulay.
\end{theorem}

\begin{theorem}\label{thm:regularity}
Let $A = \kk[x_1,\ldots,x_p]$ and
$B = \kk[y_1,\ldots,y_q]$ be polynomial rings over a field $\kk$, and
set $R=A\otimes_{\kk}B$. Let $I\subseteq A$ and $J\subseteq B$ be
nonzero proper homogeneous ideals generated in the same degree
$d\ge 1$. With respect to the standard $\mathbb N$-gradings on the
Rees algebras, we have
\[
\reg \R(I+J)
=
\max\{\reg \R(I),1\}
+
\max\{\reg \R(J),1\}
+d-2.
\]
\end{theorem}

The paper is organized as follows. In Section~\ref{sec:pre}, we recall
some standard facts about associated graded rings and Rees algebras.
In Section~\ref{sec:pd}, we prove Theorem~\ref{thm:pd}. Finally, in
Section~\ref{sec:reg}, we prove Theorem~\ref{thm:regularity} and
deduce some corollaries.

\section{Preliminaries}\label{sec:pre}

In this section, we recall some standard facts about associated graded
rings, Rees algebras, and regularity. Let $P = \kk[z_1,\ldots,z_n]$
be a standard graded polynomial ring over $\kk$. Let
$K = (f_1,\ldots,f_r)$ be a nonzero proper homogeneous ideal minimally
generated by $f_1,\ldots,f_r$, with $\deg f_i=d_i$.
Set
\[
S_K=P[T_1,\ldots,T_r].
\]
Then $\R(K)$ admits a polynomial presentation
\[
\varphi_K \colon S_K \longrightarrow \R(K),
\qquad T_i \longmapsto f_i t.
\]
We endow $S_K$ with the $\mathbb N^2$-grading given by
$\deg z_\ell=(1,0)$ and $\deg T_i=(d_i,1)$, so that $\varphi_K$
is a homogeneous homomorphism.

Throughout the paper, $\pd\R(K)$ denotes the projective dimension
of $\R(K)$ as an $S_K$-module. When a standard $\mathbb N$-grading
is specified, $\reg\R(K)$ denotes its regularity as an $S_K$-module.

Under any totalization making $\R(K)$ positively graded, the rings
$\R(K)$, $S_K$, and $\operatorname{gr}_K(P)$ have unique homogeneous
maximal ideals
\[
\mathfrak{M}_K
=
\mathfrak{m}_P\R(K)+\R(K)_+
\subseteq \R(K),
\]
\[
\widetilde{\mathfrak{M}}_K
=
(\mathfrak{m}_P,T_1,\ldots,T_r)
\subseteq S_K,
\]
and
\[
\overline{\mathfrak{M}}_K
=
\mathfrak{M}_K/K\R(K)
\subseteq \operatorname{gr}_K(P),
\]
respectively.

The following dimension formulas are standard; see, for example, [1, Section 4.5].
\begin{lemma}\label{lem:dim}
Let $K$ be a nonzero proper homogeneous ideal of $P$. Then
\[
\dim \R(K)=n+1,
\qquad
\dim \operatorname{gr}_K(P)=n.
\]
\end{lemma}

\begin{proof}
Since $K\ne 0$, we have
$\operatorname{Frac}(\mathcal R(K))	=\operatorname{Frac}(P)(t)$.
Hence $\dim\mathcal R(K)=n+1$.
On the other hand, $K\subseteq\mathfrak m_P$
and $\dim P_{\mathfrak m_P}=n$.
Thus, by \cite[Theorem~4.5.6(b)]{BH},
we obtain $\dim\operatorname{gr}_K(P)=n$.
\end{proof}

Let $I\subseteq P$ be a nonzero proper homogeneous ideal, and let
$M$ be a $P$-module. We denote by $H_I^i(M)$ the $i$th local
cohomology module of $M$ supported on $I$.

We have the following K\"unneth formula for local cohomology.

\begin{lemma}\label{lem:Kunneth}
Let $U$ and $V$ be positively $\mathbb N$-graded finitely generated
$\kk$-algebras with homogeneous maximal ideals
$\mathfrak{m}_U$ and $\mathfrak{m}_V$, respectively. Let
$U\otimes_{\kk}V$ carry the total $\mathbb N$-grading
\[
(U\otimes_{\kk}V)_r
=
\bigoplus_{a+b=r}U_a\otimes_{\kk}V_b
\]
with homogeneous maximal ideal
\[
\mathfrak{m}
=
\mathfrak{m}_U\otimes_{\kk}V
+
U\otimes_{\kk}\mathfrak{m}_V.
\]
Then
\[
H_{\mathfrak{m}}^q(U\otimes_{\kk}V)
\cong
\bigoplus_{i+j=q}
H_{\mathfrak{m}_U}^i(U)
\otimes_{\kk}
H_{\mathfrak{m}_V}^j(V).
\]
\end{lemma}

\begin{proof}
Choose homogeneous generators of $\mathfrak{m}_U$ and
$\mathfrak{m}_V$. The Cech complex of $U\otimes_{\kk}V$ with
respect to the union of these generators is the tensor product over
$\kk$ of the corresponding Cech complexes of $U$ and $V$.
Since $\kk$ is a field, the K\"unneth formula for complexes gives
the desired isomorphism.
\end{proof}

\begin{definition}
Let $U$ be a positively $\mathbb N$-graded Noetherian $\kk$-algebra
with homogeneous maximal ideal $\mathfrak{m}$, and let $M$ be a
finitely generated graded $U$-module. The depth and regularity of
$M$ are defined by
\begin{align*}
\depthop(M)
&=
\min\{i\ge 0\mid H_{\mathfrak{m}}^i(M)\neq 0\},\\
\reg(M)
&=
\max\{i+j\mid H_{\mathfrak{m}}^i(M)_j\neq 0\}.
\end{align*}
\end{definition}

\begin{lemma}\label{lem:associated_graded_rings}
Let $I\subseteq A$ and $J\subseteq B$ be nonzero proper homogeneous
ideals, and let $R=A\otimes_{\kk}B$. Then there is a canonical
isomorphism of $\mathbb N^2$-graded $\kk$-algebras
\[
\operatorname{gr}_{I+J}(R)
\cong
\operatorname{gr}_I(A)
\otimes_{\kk}
\operatorname{gr}_J(B).
\]
\end{lemma}

\begin{proof}
For all $a,b\ge 0$, the natural multiplication map
$A\otimes_{\kk}B\to R$ identifies $I^a\otimes_{\kk}J^b$
with $I^aJ^b\subseteq R$.

Since $I$ and $J$ are homogeneous ideals contained in the
homogeneous maximal ideals of $A$ and $B$, respectively, we have
\[
\bigcap_{a\ge 0}I^a=0
\qquad\text{and}\qquad
\bigcap_{b\ge 0}J^b=0.
\]

Choose graded $\kk$-vector space complements $V_a\subseteq I^a$
and $W_b\subseteq J^b$ such that
\[
I^a=V_a\oplus I^{a+1},
\qquad
J^b=W_b\oplus J^{b+1}.
\]
Note that
\[
V_a\cong I^a/I^{a+1},
\qquad
W_b\cong J^b/J^{b+1}
\]
as $\kk$-vector spaces. It follows that
\[
I^a=\bigoplus_{i\ge a}V_i,
\qquad
J^b=\bigoplus_{j\ge b}W_j.
\]
Therefore,
\begin{align*}
(I+J)^s
&=
\sum_{a+b=s}I^aJ^b\\
&=
\sum_{a+b=s}
\bigoplus_{i\ge a,\,j\ge b}
V_i\otimes_{\kk}W_j\\
&=
\bigoplus_{i+j\ge s}V_i\otimes_{\kk}W_j.
\end{align*}

Consequently, for each $s\ge 0$, the canonical map
\[
\bigoplus_{a+b=s}
(I^a/I^{a+1})\otimes_{\kk}(J^b/J^{b+1})
\longrightarrow
(I+J)^s/(I+J)^{s+1},
\qquad
\overline f\otimes\overline g
\longmapsto
\overline{fg},
\]
is an isomorphism of $\kk$-vector spaces. Summing over all
$s\ge 0$, we obtain an $\mathbb N^2$-graded algebra homomorphism
\[
\operatorname{gr}_I(A)\otimes_{\kk}\operatorname{gr}_J(B)
\longrightarrow
\operatorname{gr}_{I+J}(R)
\]
that is bijective in every degree. Hence, it is an isomorphism
of graded algebras.
\end{proof}

\section{Projective dimension and Cohen--Macaulayness}\label{sec:pd}

In this section, we prove Theorem~\ref{thm:pd}. The key ingredient
is the following depth identity, which combines a theorem of
Huckaba and Marley~\cite[Theorem~3.10]{HM} and a theorem of
Lipman~\cite[Theorem~5]{L}. In the following, for an
$\mathbb N$-graded $\kk$-algebra $U$, $\depthop U$ means the
depth at its unique homogeneous maximal ideal.

\begin{lemma}\label{lem:depth-identity}
Let $P=\kk[z_1,\ldots,z_n]$ be a polynomial ring over a field
$\kk$, and let $K\subseteq P$ be a nonzero proper homogeneous
ideal. Then
\[
\depthop\R(K)
=
\depthop\operatorname{gr}_K(P)+1.
\]
\end{lemma}

\begin{proof}
Let $\mathfrak{m}=\mathfrak{m}_P$,
$\mathfrak{M}=\mathfrak{M}_K\subseteq\R(K)$, and
$\overline{\mathfrak{M}}=\overline{\mathfrak{M}}_K
\subseteq\operatorname{gr}_K(P)$.

Denote by $P_{\mathfrak{m}}$ the localization of $P$ at
$\mathfrak{m}$ and set $K_{\mathfrak{m}}=KP_{\mathfrak{m}}$.
Since the formation of the Rees algebra and the associated
graded ring commutes with localization, we have
\[
\R(K)\otimes_P P_{\mathfrak{m}}
\cong \R(K_{\mathfrak{m}})
\quad \text{and}
\quad
\operatorname{gr}_K(P)\otimes_P P_{\mathfrak{m}}
\cong
\operatorname{gr}_{K_{\mathfrak{m}}}(P_{\mathfrak{m}}).
\]
Further localization at the corresponding homogeneous maximal
ideals gives
\[
\R(K)_{\mathfrak{M}}
\cong
\R(K_{\mathfrak{m}})_{\mathfrak{n}}
\quad
\text{and}
\quad
\operatorname{gr}_K(P)_{\overline{\mathfrak{M}}}
\cong
\operatorname{gr}_{K_{\mathfrak{m}}}(P_{\mathfrak{m}})
_{\overline{\mathfrak{n}}},
\]
where
\[
\mathfrak{n}
=
\mathfrak{m}P_{\mathfrak{m}}\R(K_{\mathfrak{m}})
+
\R(K_{\mathfrak{m}})_+
\quad
\text{and}\quad
\overline{\mathfrak{n}}
=
\mathfrak{n}/K_{\mathfrak{m}}\R(K_{\mathfrak{m}}).
\]
Thus,
\[
\depthop\R(K)
=
\depthop\R(K_{\mathfrak{m}})
\quad \text{and}
\quad
\depthop\operatorname{gr}_K(P)
=
\depthop\operatorname{gr}_{K_{\mathfrak{m}}}(P_{\mathfrak{m}}).
\]

Note that $(P_{\mathfrak{m}},\mathfrak{m}P_{\mathfrak{m}})$
is a regular local ring of dimension $n$, and $K_{\mathfrak{m}}$
is a nonzero proper ideal. By Lemma~\ref{lem:dim},
\[
\dim\operatorname{gr}_{K_{\mathfrak{m}}}(P_{\mathfrak{m}})=n
\quad
\text{and}
\quad
\dim\R(K_{\mathfrak{m}})=n+1.
\]
We consider two cases.

\smallskip
\noindent\textbf{Case 1.}
$\operatorname{gr}_{K_{\mathfrak{m}}}(P_{\mathfrak{m}})$
is not Cohen--Macaulay. Then
\[
\depthop\operatorname{gr}_{K_{\mathfrak{m}}}(P_{\mathfrak{m}})
<n
=
\depthop P_{\mathfrak{m}}.
\]
By \cite[Theorem~3.10]{HM}, we have
\[
\depthop\R(K_{\mathfrak{m}})
=
\depthop\operatorname{gr}_{K_{\mathfrak{m}}}
(P_{\mathfrak{m}})+1.
\]

\smallskip
\noindent\textbf{Case 2.}
$\operatorname{gr}_{K_{\mathfrak{m}}}(P_{\mathfrak{m}})$
is Cohen--Macaulay. Since $P_{\mathfrak{m}}$ is regular,
all its localizations are regular and hence pseudo-rational.
Moreover, since $K_{\mathfrak{m}}\neq 0$ and
$P_{\mathfrak{m}}$ is a domain, we have
\[
\dim(P_{\mathfrak{m}}/K_{\mathfrak{m}})<n.
\]
Thus, the hypotheses of \cite[Theorem~5]{L} are
satisfied, and $\R(K_{\mathfrak{m}})$ is Cohen--Macaulay.
Consequently,
\[
\depthop\R(K_{\mathfrak{m}})=n+1.
\]

In both cases, we obtain
\[
\depthop\R(K)
=
\depthop\operatorname{gr}_K(P)+1,
\]
as desired.
\end{proof}

\begin{proof}[Proof of Theorem~\ref{thm:pd}]
Choose a common positive $\mathbb N$-grading on
$\R(I)$, $\R(J)$, and $\R(I+J)$. By
Lemma~\ref{lem:associated_graded_rings}, we have an
isomorphism of graded $\kk$-algebras
\[
\operatorname{gr}_{I+J}(R)
\cong
\operatorname{gr}_I(A)\otimes_{\kk}\operatorname{gr}_J(B).
\]
By the K\"unneth formula (Lemma~\ref{lem:Kunneth}), we have
\[
H_{\overline{\mathfrak{M}}_{I+J}}^q
\bigl(\operatorname{gr}_{I+J}(R)\bigr)
\cong
\bigoplus_{i+j=q}
H_{\overline{\mathfrak{M}}_I}^i
\bigl(\operatorname{gr}_I(A)\bigr)
\otimes_{\kk}
H_{\overline{\mathfrak{M}}_J}^j
\bigl(\operatorname{gr}_J(B)\bigr).
\]
Hence, by the definition of depth,
\[
\depthop\operatorname{gr}_{I+J}(R)
=
\depthop\operatorname{gr}_I(A)
+
\depthop\operatorname{gr}_J(B).
\]
Applying Lemma~\ref{lem:depth-identity}, we obtain
\begin{align*}
\depthop\R(I+J)
&=
\depthop\operatorname{gr}_{I+J}(R)+1\\
&=
\depthop\operatorname{gr}_I(A)
+
\depthop\operatorname{gr}_J(B)+1\\
&=
\depthop\R(I)+\depthop\R(J)-1.
\end{align*}

Let $\mu(K)$ denote the minimal number of generators of an
ideal $K$. Since the union of minimal generating sets of
$I$ and $J$ is a minimal generating set of $I+J$, we have
\[
\mu(I+J)=\mu(I)+\mu(J).
\]
Consequently, the minimal polynomial presentations satisfy
\[
S_{I+J}\cong S_I\otimes_{\kk}S_J,
\]
and hence
\[
\dim S_{I+J}=\dim S_I+\dim S_J.
\]
By the Auslander--Buchsbaum formula, we obtain
\begin{align*}
\pd\R(I+J)
&=\dim S_{I+J}-\depthop\R(I+J)\\
&=\dim S_I+\dim S_J
-\depthop\R(I)-\depthop\R(J)+1\\
&=\pd\R(I)+\pd\R(J)+1.
\end{align*}

Finally, by Lemma~\ref{lem:dim},
\[
\dim\R(I+J)
=
\dim\R(I)+\dim\R(J)-1.
\]
Together with the depth formula above, this shows that
$\R(I+J)$ is Cohen--Macaulay if and only if both
$\R(I)$ and $\R(J)$ are Cohen--Macaulay.
\end{proof}

\section{Castelnuovo--Mumford regularity}\label{sec:reg}

In this section, we assume that $I\subseteq A$ and $J\subseteq B$
are equigenerated in the same degree $d\ge 1$. For a nonzero proper homogeneous ideal
$K=(f_1,\ldots,f_r)\subseteq P=\kk[z_1,\ldots,z_n]$
generated by forms of degree $d\ge 1$, the Rees algebra
$\R(K)$ becomes a standard graded $\kk$-algebra by setting
\[
\deg z_\ell=1,
\qquad
\deg t=1-d.
\]
In particular, $\deg(f_i t)=1$. The associated graded ring
$\operatorname{gr}_K(P)=\R(K)/K\R(K)$ inherits this grading.

We use the convention that, for a graded module $M$,
\[
M(a)_j=M_{a+j}.
\]

We first recall the following standard regularity lemma.

\begin{lemma}\label{lem:reg_exact_seq}
Let $S$ be a polynomial ring over a field $\kk$, and let
\[
0\longrightarrow M_1\longrightarrow M_2
\longrightarrow M_3\longrightarrow 0
\]
be a short exact sequence of finitely generated graded
$S$-modules. Then
\begin{enumerate}
    \item $\reg M_2\le\max\{\reg M_1,\reg M_3\}$;
    \item $\reg M_1\le\max\{\reg M_2,\reg M_3+1\}$;
    \item $\reg M_3\le\max\{\reg M_2,\reg M_1-1\}$.
\end{enumerate}
In particular, if $\reg M_1>\reg M_2$, then
\[
\reg M_3=\reg M_1-1.
\]
\end{lemma}

For a finitely generated graded module $M$ over a polynomial
ring $S$, we will also use the standard description of
Castelnuovo--Mumford regularity in terms of graded Betti numbers
(see, for example, \cite[Theorem~1.2]{EG}):
\[
\reg(M)
=
\max\{j-i\mid
\operatorname{Tor}_i^S(M,\kk)_j\neq 0\}.
\]

The link between $\reg\R(K)$ and
$\reg\operatorname{gr}_K(P)$ is given in the next lemma.

\begin{lemma}\label{lem:reg_associated}
Let $P=\kk[z_1,\ldots,z_n]$ be a standard graded polynomial
ring over a field $\kk$, and let $K\subseteq P$ be a nonzero
proper homogeneous ideal equigenerated in degree $d\ge 2$.
Then
\begin{enumerate}
    \item $\reg(\R(K)_+)=\max\{\reg\R(K),1\}$;
    \item
    \(
    \reg\operatorname{gr}_K(P)
    =
    \max\{\reg\R(K),1\}+d-2.
    \)
\end{enumerate}
\end{lemma}

\begin{proof}
(a) Consider the short exact sequence of finitely generated
graded $\R(K)$-modules
\[
0\longrightarrow\R(K)_+
\longrightarrow\R(K)\longrightarrow P\longrightarrow0.
\]
Since $\reg(P)=0$, Lemma~\ref{lem:reg_exact_seq} gives
\[
\reg(\R(K)_+)
\le
\max\{\reg\R(K),1\}
\]
and
\[
\reg\R(K)
\le
\max\{\reg(\R(K)_+),0\}.
\]
Furthermore, since $\R(K)_+$ is generated as an $\R(K)$-module,
and hence as an $S_K$-module, by the elements $f_i t$,
all of degree $1$, we have
\[
\operatorname{Tor}_0^{S_K}(\R(K)_+,\kk)_1\neq0.
\]
Thus,
\[
\reg(\R(K)_+)\ge1,
\]
and consequently,
\[
\reg(\R(K)_+)=\max\{\reg\R(K),1\}.
\]

(b) Since $\R(K)\subseteq P[t]$ is an integral domain,
multiplication by $t$ induces a graded isomorphism
\[
K\R(K)\longrightarrow\R(K)_+(1-d).
\]
Indeed,
\[
K\R(K)
=
\bigoplus_{j\ge0}K^{j+1}t^j
\]
and multiplication by $t$ identifies this module with
\[
\bigoplus_{j\ge0}K^{j+1}t^{j+1}
=
\R(K)_+.
\]
The shift is determined by $\deg t=1-d$. Hence,
\[
\begin{aligned}
\reg(K\R(K))
&=\reg(\R(K)_+(1-d))\\
&=\reg(\R(K)_+)+d-1\\
&=\max\{\reg\R(K),1\}+d-1.
\end{aligned}
\]

Now consider the short exact sequence
\[
0\longrightarrow K\R(K)
\longrightarrow\R(K)
\longrightarrow\operatorname{gr}_K(P)
\longrightarrow0.
\]
Since $d\ge2$, we have
\[
\reg(K\R(K))>\reg\R(K).
\]
By Lemma~\ref{lem:reg_exact_seq}, it follows that
\[
\begin{aligned}
\reg\operatorname{gr}_K(P)
&=\reg(K\R(K))-1\\
&=\max\{\reg\R(K),1\}+d-2.
\end{aligned}
\]
The conclusion follows.
\end{proof}

\begin{proof}[Proof of Theorem~\ref{thm:regularity}]
If $d=1$, then $I+J$ is generated by at least two linearly
independent linear forms, since $I$ and $J$ are nonzero ideals
in disjoint sets of variables. After a linear change of
coordinates, its Rees algebra has the standard determinantal
presentation given by the $2\times2$ minors of a generic
$2\times r$ matrix, where $r=\mu(I)+\mu(J)\ge2$.
The Eagon--Northcott resolution shows that this quotient has
regularity $1$; see also the determinantal presentation in
\cite{HPT}. On the other hand,
\[
\max\{\reg\R(I),1\}
=
\max\{\reg\R(J),1\}=1.
\]
Thus, the desired formula holds when $d=1$.

We may therefore assume that $d\ge2$. By
Lemma~\ref{lem:associated_graded_rings}, we have
\[
\operatorname{gr}_{I+J}(R)
\cong
\operatorname{gr}_I(A)\otimes_{\kk}\operatorname{gr}_J(B).
\]
Let $\mathbb F$ and $\mathbb G$ be minimal graded free
resolutions of $\operatorname{gr}_I(A)$ and
$\operatorname{gr}_J(B)$ over $S_I$ and $S_J$, respectively.
Since
\[
S_{I+J}\cong S_I\otimes_{\kk}S_J,
\]
the complex $\mathbb F\otimes_{\kk}\mathbb G$ is a minimal
graded free resolution of $\operatorname{gr}_{I+J}(R)$
over $S_{I+J}$. Hence,
\[
\reg\operatorname{gr}_{I+J}(R)
=
\reg\operatorname{gr}_I(A)
+
\reg\operatorname{gr}_J(B).
\]

Applying Lemma~\ref{lem:reg_associated} to $I$, $J$, and
$I+J$, we obtain
\begin{align*}
\max\{\reg\R(I+J),1\}+d-2
={}&
\max\{\reg\R(I),1\}+d-2\\
&+
\max\{\reg\R(J),1\}+d-2.
\end{align*}
Since $d\ge2$, the right-hand side after adding $2-d$
is at least $2$. Therefore,
$\reg\R(I+J)>1$, and we conclude that
\[
\reg\R(I+J)
=
\max\{\reg\R(I),1\}
+
\max\{\reg\R(J),1\}
+d-2.
\]
This completes the proof.
\end{proof}

\begin{corollary}\label{cor:components}
Let $G_1,\ldots,G_k$, with $k\ge2$, be graphs on pairwise
disjoint vertex sets, each with at least one edge. For
\(
G=\bigsqcup_{i=1}^k G_i,
\)
we have
\begin{align*}
\reg\R(I(G))
&=
\sum_{i=1}^k
\max\{\reg\R(I(G_i)),1\},\\
\pd\R(I(G))
&=
\sum_{i=1}^k\pd\R(I(G_i))+k-1.
\end{align*}
In particular, $\R(I(G))$ is Cohen--Macaulay if and only if
$\R(I(G_i))$ is Cohen--Macaulay for every $i=1,\ldots,k$.
\end{corollary}

\begin{proof}
Since the edge ideal of a disjoint union is the sum of the
edge ideals of its components, and each edge ideal is
generated in degree $2$, the conclusion follows immediately
from Theorem~\ref{thm:pd} and Theorem~\ref{thm:regularity}
by induction on the number of connected components.
\end{proof}

\begin{remark}
For $k=2$, Corollary~\ref{cor:components} gives an affirmative answer to a question of Herzog and Hibi~\cite[Remark~1.6]{HH}. Furthermore, let $G = kC_{2m+1}$ be the disjoint union of $k$ copies of the odd cycle $C_{2m+1}$. By Theorem~\ref{thm:regularity} and \cite[Corollary~3.10]{HLV}, $\reg \R(I(G)) = k(m+1)$, while the matching number of $G$ is $\operatorname{mat}(G) = km$. By Theorem~\ref{thm:pd}, $\R(I(G))$ is also Cohen--Macaulay. Hence, this yields a family of graphs whose Rees algebras are Cohen--Macaulay and for which $\reg \R(I(G)) - \operatorname{mat}(G)$ can be arbitrarily large, confirming the remark of Herzog and Hibi~\cite[Remark~1.6]{HH}.
\end{remark}

\section*{Acknowledgments}

Tran Quang Hoa and Cao Huy Linh are supported by the Vietnam
National Program for the Development of Mathematics 2021--2030
under grant number B2027-CTT-02.

\end{document}